\documentclass[preprint,11pt,times,nopreprintline]{elsarticle}

\usepackage{amsmath,amssymb,amsfonts,amsthm}
\usepackage{graphicx,multirow,mathrsfs}
\usepackage[title]{appendix}
\usepackage{xcolor,textcomp,manyfoot,booktabs}
\usepackage{algorithm,algorithmicx,algpseudocode,listings}
\usepackage{geometry}
\usepackage{setspace}
\usepackage[
colorlinks=true,
linkcolor=blue,
anchorcolor=blue,
citecolor=blue
]{hyperref}

\newcommand{\manuscriptheadfont}{%
	\normalfont\fontseries{bx}\selectfont\boldmath}
\newcommand{\manuscriptsubheadfont}{%
	\normalfont\fontseries{bx}\itshape\selectfont\boldmath}

\newtheoremstyle{manuscriptplain}
{\topsep}{\topsep}{\itshape}{}
{\manuscriptheadfont}{.}{0.5em}
{\thmname{#1}\thmnumber{ #2}\thmnote{ (#3)}}

\newtheoremstyle{manuscriptupright}
{\topsep}{\topsep}{\normalfont}{}
{\manuscriptheadfont}{.}{0.5em}
{\thmname{#1}\thmnumber{ #2}\thmnote{ (#3)}}

\theoremstyle{manuscriptplain}
\newtheorem{theorem}{Theorem}[section]
\newtheorem{corollary}[theorem]{Corollary}
\newtheorem{lemma}[theorem]{Lemma}

\theoremstyle{manuscriptupright}

\numberwithin{equation}{section}

\makeatletter
\AtBeginDocument{%
	\renewcommand{\section}{%
		\@startsection{section}{1}{\z@}%
		{18\p@ \@plus 6\p@ \@minus 3\p@}%
		{9\p@ \@plus 6\p@ \@minus 3\p@}%
		{\normalsize\manuscriptheadfont}}%
	\renewcommand{\subsection}{%
		\@startsection{subsection}{2}{\z@}%
		{12\p@ \@plus 6\p@ \@minus 3\p@}%
		{3\p@ \@plus 6\p@ \@minus 3\p@}%
		{\normalsize\manuscriptsubheadfont}}%
	\renewcommand{\subsubsection}{%
		\@startsection{subsubsection}{3}{\z@}%
		{12\p@ \@plus 6\p@ \@minus 3\p@}%
		{\p@}%
		{\normalsize\manuscriptsubheadfont}}%
}
\makeatother

\providecommand{\backmatter}{}
\providecommand{\bmhead}[1]{%
	\par\medskip\noindent{\manuscriptheadfont #1}\quad}

\begin{document}
	
	\begin{frontmatter}
		
		\title{A weight criterion for dense hypercyclic algebras on unrooted trees}
		
		\author[aff1]{Xiang Chen\corref{cor1}}
		\ead{2020233018@tju.edu.cn}
		
		\author[aff1]{Jun-ting Dong}
		\ead{djt@tju.edu.cn}
		
		\author[aff1]{Ze-hua Zhou}
		\ead{zhzhou@tju.edu.cn}
		
		\cortext[cor1]{Corresponding author.}
		
		\affiliation[aff1]{organization={School of Mathematics, Tianjin University},
			city={Tianjin}, postcode={300350},
			country={P. R. China}}
		
	\begin{abstract}
		We establish a new interpolation lemma for weighted power sums
		based on the Banach contraction principle, which allows us to
		cancel the contributions of finitely many monomials simultaneously
		by an arbitrarily small perturbation.
		Using this approach, we give a complete affirmative answer to
		an open question posed by Abbar and Costa Jr.\ concerning
		hypercyclic algebras for weighted backward shifts on
		$\ell^p$-spaces of unrooted directed trees, $1\le p<\infty$,
		endowed with coordinatewise multiplication.
		More precisely, we prove that their necessary weight condition
		is also sufficient for the existence of a dense, countably
		generated, free hypercyclic algebra.
		In particular, on $\ell^1$, hypercyclicity alone guarantees
		the existence of such an algebra.
	\end{abstract}
		
		\begin{keyword}
			Hypercyclic algebra, weighted backward shift, unrooted directed tree,
			linear dynamics
			\MSC[2020] Primary 47A16; Secondary 47B37, 05C05
		\end{keyword}
		
	\end{frontmatter}
	
\section{Introduction}

Let $T$ be a continuous linear operator on a separable complex
Fr\'echet space $X$. A vector $x\in X$ is called \emph{hypercyclic}
for $T$ if its orbit $\{T^nx:n\ge0\}$ is dense in $X$.
We denote by $HC(T)$ the set of all hypercyclic vectors for $T$
and call $T$ \emph{hypercyclic} if $HC(T)\ne\varnothing$.
When $X$ is a Fr\'echet algebra, a nonzero subalgebra
$\mathcal A\subseteq X$ is called a \emph{hypercyclic algebra}
for $T$ if $\mathcal A\setminus\{0\}\subseteq HC(T)$.
We refer to~\cite{BM,CC} for general background on linear dynamics
and to~\cite{BCP2021,BP2020,FG2020Shifts} for results on
hypercyclic algebras.

Grosse-Erdmann and Papathanasiou~\cite{GP2023} characterized
hypercyclic weighted backward shifts on $\ell^p$-spaces
$(1\le p<\infty)$ and $c_0$-spaces of directed trees.
Recently, Abbar and Costa Jr.~\cite{AC2026} investigated
the existence of hypercyclic algebras for these operators
under coordinatewise multiplication and obtained complete
characterizations for rooted trees.
For unrooted trees, they established a necessary weight condition
on $\ell^p$-spaces~\cite[Theorem~4.1]{AC2026} and a stronger
sufficient condition~\cite[Theorem~4.4]{AC2026}, leaving open
whether the former is also sufficient
\cite[Question~2]{AC2026}.

In this paper, we give a complete affirmative answer to this
question. Our main ingredient is a new interpolation lemma for
weighted power sums (Lemma~\ref{lem:power-sum}), established
via the Banach contraction principle. Exploiting the common
ancestors of vertices in the same generation, we use this
lemma to cancel the contributions of finitely many monomials
simultaneously by an arbitrarily small perturbation.
This enables us to characterize the weighted backward shifts
on $\ell^p$-spaces of unrooted directed trees that support
a dense, countably generated, free hypercyclic algebra.
	
\section{Main Result}

A \emph{directed tree} is a directed graph whose underlying undirected
graph is a tree and in which each vertex has at most one incoming
edge~\cite{GP2023}.
Let $A$ be a countable unrooted leafless directed tree. Each vertex
$v$ has a unique parent $\operatorname{par}(v)$ and a nonempty set
of children $\operatorname{Chi}(v)$. Write
$\operatorname{Chi}^n(v)=\{u:\operatorname{par}^n(u)=v\}$ for $n\ge0$.
For nonzero complex weights $(\lambda_u)_{u\in A}$, the backward shift
on $\ell^p(A)$ with coordinatewise multiplication satisfies
\[
(B_\lambda f)(v)=\sum_{u\in\operatorname{Chi}(v)}\lambda_u f(u),
\qquad
B_\lambda^n e_u=\lambda(\operatorname{par}^n(u)\to u)
e_{\operatorname{par}^n(u)},
\]
where $e_u$ is the coordinate vector at $u$ and $\lambda(v\to u)$
is the product of the weights along the path from $v$ to $u$,
excluding $v$, with $\lambda(v\to v)=1$.

Fix a vertex at level zero and increase the level by one from parent
to child. Write $\operatorname{Gen}_n$ for the vertices at level
$n\in\mathbb Z$. Then $u\sim v$ means that $u$ and $v$ belong to the
same generation, equivalently that
$\operatorname{par}^m(u)=\operatorname{par}^m(v)$ for some $m\ge0$.

We consider algebras generated by polynomial combinations with zero
constant term. The generators are free if no nonzero such polynomial
vanishes on a finite tuple of distinct generators.
	
	\begin{theorem}\label{thm:main-unrooted}
		Let $1\le p<\infty$ and suppose that $B_\lambda$ is bounded on
		$\ell^p(A)$. The following are equivalent.
		\begin{enumerate}
			\item[\textup{(i)}] $B_\lambda$ supports a dense, countably generated,
			free hypercyclic algebra.
			\item[\textup{(ii)}] The vectors generating a hypercyclic algebra
			for $B_\lambda$ are dense in $\ell^p(A)$.
			\item[\textup{(iii)}] The set of $f\in\ell^p(A)$ with
			$f^m\in HC(B_\lambda)$ for every integer $m\ge1$ is residual.
			\item[\textup{(iv)}] The set of $f\in\ell^p(A)$ with
			$f^m\in HC(B_\lambda)$ for some integer $m\ge p$ is dense.
			\item[\textup{(v)}] There is a sequence $(n_k)$ of nonnegative integers such that,
			for every $v\in A$,
			\begin{gather}
				\sup_{u\in\operatorname{Chi}^{n_k}(v)}
				|\lambda(v\to u)|\longrightarrow\infty,\label{eq:unrooted-cond-1}\\
				\max\!\left(
				\frac{1}{|\lambda(\operatorname{par}^{n_k}(v)\to v)|},\;
				\sup_{u\in\operatorname{Chi}^{n_k}(\operatorname{par}^{n_k}(v))}
				\frac{|\lambda(\operatorname{par}^{n_k}(u)\to u)|}
				{|\lambda(\operatorname{par}^{n_k}(v)\to v)|}
				\right)\longrightarrow\infty.\label{eq:unrooted-cond-2}
			\end{gather}
		\end{enumerate}
	\end{theorem}
	
	Every dense hypercyclic algebra yields \textup{(ii)} by taking its
	nonzero elements. Thus \textup{(v)} characterizes the existence of
	a dense hypercyclic algebra. In \textup{(v)}, \eqref{eq:unrooted-cond-1}
	forces $n_k\to\infty$.
	
	For $p=1$, condition~\textup{(v)} is the hypercyclicity criterion
	in \cite[Theorem~5.3]{GP2023}. This settles the $\ell^1$ case of
	\cite[Question~5]{AC2026}.
	
	\begin{corollary}\label{cor:l1-unrooted}
		A bounded weighted backward shift on $\ell^1(A)$ is hypercyclic
		if and only if it supports a dense, countably generated, free
		hypercyclic algebra.
	\end{corollary}
	
	\section{Preliminaries and an exact power-sum lemma}\label{sec:prelim}
	
	Write $B_p(f,r)$ for the open ball of radius $r$ about $f$ in $\ell^p(A)$.
	For $u=(u_1,\ldots,u_d)$ and $\alpha\in\mathbb N_0^d\setminus\{0\}$,
	set $u^\alpha=\prod_{\alpha_j>0}u_j^{\alpha_j}$. We use the following
	form of the Baire criterion.
	
	\begin{theorem}[{\cite[Theorem~2.1]{BCP2021}}]\label{thm:bcp-criterion}
		Let $T$ be a bounded linear operator on a separable commutative
		Banach algebra $X$. Suppose that for every $d\ge1$, finite nonempty
		$P\subseteq\mathbb N_0^d\setminus\{0\}$ and nonempty open sets
		$U_1,\ldots,U_d,V,W\subseteq X$ with $0\in W$, there exist
		$u\in\prod_{j=1}^d U_j$, $\beta\in P$ and $N\ge1$ such that
		$T^N(u^\beta)\in V$ and $T^N(u^\alpha)\in W$ for all
		$\alpha\in P\setminus\{\beta\}$. Then $T$ supports a dense,
		countably generated, free hypercyclic algebra.
	\end{theorem}
	
	\begin{lemma}[{\cite[Lemma~2.5]{AC2026}}]\label{lem:linear-form}
		For $P$ as above, set $L_\alpha(s)=\sum_{j=1}^d\alpha_js_j$.
		There exist $s\in(0,\infty)^d$ and $\beta\in P$ such that
		$1=L_\beta(s)<L_\alpha(s)$ for all $\alpha\in P\setminus\{\beta\}$.
	\end{lemma}
	
	\begin{lemma}\label{lem:power-sum}
		Let $L_1>\cdots>L_M\ge1$ be integers and let $(a_n)_{n\ge1}$ be
		a sequence of nonzero complex numbers with $|a_n|\to\infty$.
		For any $y_1,\ldots,y_M\in\mathbb C$ and $\varepsilon>0$, there exist
		$1\le n_0<\cdots<n_M$ and $w_0,\ldots,w_M\in\mathbb C$ such that
		\[
		\max_{0\le r\le M}|w_r|<\varepsilon
		\qquad\text{and}\qquad
		\sum_{r=0}^M a_{n_r}w_r^{L_q}=y_q\quad(1\le q\le M).
		\]
	\end{lemma}
	
	\begin{proof}
		Since only finitely many powers occur, choose $0<\delta\le 1/2$
		so small that
		\begin{equation}\label{eq:binomial-bound}
			\bigl|(1+z)^{L_q-1}-1\bigr|
			\le\frac{1}{4M^2L_1}
			\qquad (|z|\le\delta,\ 1\le q\le M).
		\end{equation}
		In particular, $|1+z|^{L_q-1}\le 2$ whenever $|z|\le\delta$.
		Set
		\[
		\tau:=\min\left\{\frac{\delta}{2M^2},
		\frac{1}{8M^2L_1}\right\}.
		\]
		
		\smallskip
		\noindent\textbf{Step 1. Construction of the initial values.}
		We construct indices $n_0<\cdots<n_M$ and scalars
		$z_0,\ldots,z_M$ with $|z_r|<2\varepsilon/3$ by induction.
		For each $1\le q\le M$, we require
		\[
		R_q:=y_q-\sum_{i=0}^{q-1}a_{n_i}z_i^{L_q},
		\qquad |R_q|\ge 1,\qquad a_{n_q}z_q^{L_q}=R_q.
		\]
		Setting
		\[
		C_{q,r}:=\frac{a_{n_r}z_r^{L_q}}{R_q}
		\qquad (1\le q,r\le M),
		\]
		we have $C_{q,q}=1$. To obtain a nearly bidiagonal Jacobian
		in Step~2, we also require
		\begin{equation}\label{eq:A-bounds}
			|1+C_{q,q-1}|\le\tau \quad (2\le q\le M),
			\qquad
			|C_{q,r}|\le\tau \quad (r<q-1\ \text{or}\ r>q).
		\end{equation}
		
		Choose $n_0$ sufficiently large that an $L_1$-th root $z_0$
		of $(y_1-1)/a_{n_0}$ satisfies $|z_0|<2\varepsilon/3$.
		Then $R_1=1$.
		
		Let $1\le r\le M$ and suppose that $(n_i,z_i)$ have been
		chosen for $0\le i<r$ with $n_0<\cdots<n_{r-1}$ and
		$|z_i|<2\varepsilon/3$ such that
		\[
		a_{n_q}z_q^{L_q}=R_q\quad (1\le q<r),
		\qquad
		|R_q|\ge 1\quad (1\le q\le r),
		\]
		and that the entries $C_{q,i}$ with $1\le q\le r$ and
		$1\le i<r$ satisfy the corresponding bounds in
		\eqref{eq:A-bounds}.
		For each $n_r>n_{r-1}$, let $z_r$ be any $L_r$-th root of
		$R_r/a_{n_r}$. Since $R_r$ is fixed, $|z_r|\to 0$ as
		$n_r\to\infty$. Moreover, the strict ordering of the
		exponents gives
		\[
		|a_{n_r}z_r^{L_q}|
		=|R_r|^{L_q/L_r}|a_{n_r}|^{1-L_q/L_r}
		\longrightarrow
		\begin{cases}
			0, & q<r,\\
			+\infty, & q>r.
		\end{cases}
		\]
		In particular, $C_{q,r}\to 0$ for every $q<r$.
		
		If $r<M$, then
		\[
		R_{r+1}
		=y_{r+1}-\sum_{i=0}^{r-1}a_{n_i}z_i^{L_{r+1}}
		-a_{n_r}z_r^{L_{r+1}}.
		\]
		Since the first two terms are independent of $n_r$,
		we have $|R_{r+1}|\to\infty$ and hence
		\[
		1+C_{r+1,r}
		=\frac{y_{r+1}-\sum_{i=0}^{r-1}a_{n_i}z_i^{L_{r+1}}}
		{R_{r+1}}
		\longrightarrow 0,
		\qquad
		C_{r+1,i}\longrightarrow 0\quad (1\le i<r).
		\]
		Thus we may choose $n_r>n_{r-1}$ sufficiently large that
		$|z_r|<2\varepsilon/3$ and $|C_{q,r}|\le\tau$ for $q<r$.
		If $r<M$, the same choice ensures $|R_{r+1}|\ge 1$ and
		the bounds in \eqref{eq:A-bounds} for row $r+1$ below
		the diagonal. This completes the induction.
		
		\smallskip
		\noindent\textbf{Step 2. Simultaneous correction.}
		Keep $w_0=z_0$ fixed and write $w_r=z_r(1+\eta_r)$ for
		$1\le r\le M$. We seek a zero of the map
		$G\colon\mathbb C^M\to\mathbb C^M$ defined by
		\[
		G_q(\eta):=\frac{1}{R_q}
		\biggl(\sum_{r=0}^M a_{n_r}w_r^{L_q}-y_q\biggr)
		\qquad (1\le q\le M).
		\]
		Since $\sum_{r=0}^q a_{n_r}z_r^{L_q}=y_q$ by Step~1,
		we have
		\[
		G_q(\eta)
		=\sum_{r=1}^M C_{q,r}\bigl[(1+\eta_r)^{L_q}-1\bigr]
		+\sum_{r=q+1}^M C_{q,r}.
		\]
		It follows from \eqref{eq:A-bounds} that
		$\|G(0)\|_\infty\le M\tau$. Moreover,
		\[
		\frac{\partial G_q}{\partial\eta_r}(\eta)
		=L_q C_{q,r}(1+\eta_r)^{L_q-1}
		\qquad (1\le q,r\le M).
		\]
		
		Consider the lower bidiagonal matrix $J_0$ defined by
		\[
		(J_0\xi)_q=L_q(\xi_q-\xi_{q-1})
		\qquad (1\le q\le M),\qquad \xi_0:=0.
		\]
		Solving $J_0\xi=u$ successively gives
		\[
		\xi_q=\sum_{j=1}^q\frac{u_j}{L_j},
		\qquad
		\|J_0^{-1}\|_{\infty\to\infty}
		=\sum_{j=1}^M\frac{1}{L_j}\le M.
		\]
		By \eqref{eq:A-bounds},
		$|L_qC_{q,r}-(J_0)_{q,r}|\le L_1\tau$ for all $q,r$.
		Thus, for every $\eta$ in the closed ball
		$K=\{\eta\in\mathbb C^M:\|\eta\|_\infty\le\delta\}$,
		\eqref{eq:binomial-bound} yields
		\[
		\begin{aligned}
			\left|\frac{\partial G_q}{\partial\eta_r}(\eta)
			-(J_0)_{q,r}\right|
			&\le |L_qC_{q,r}-(J_0)_{q,r}|\,|1+\eta_r|^{L_q-1}+|(J_0)_{q,r}|\,
			\bigl|(1+\eta_r)^{L_q-1}-1\bigr|\\
			&\le 2L_1\tau+\frac{1}{4M^2}
			\le\frac{1}{2M^2}.
		\end{aligned}
		\]
		Consequently,
		$\|DG(\eta)-J_0\|_{\infty\to\infty}\le 1/(2M)$.
		
		Define $\Phi(\eta):=\eta-J_0^{-1}G(\eta)$ on $K$.
		By the preceding estimates and the choice of $\tau$,
		\[
		\|\Phi(0)\|_\infty
		\le\|J_0^{-1}\|_{\infty\to\infty}\|G(0)\|_\infty
		\le M^2\tau\le\frac{\delta}{2},
		\]
		and
		\[
		\|D\Phi(\eta)\|_{\infty\to\infty}
		\le\|J_0^{-1}\|_{\infty\to\infty}
		\|J_0-DG(\eta)\|_{\infty\to\infty}
		\le\frac12.
		\]
		Hence $\Phi$ is $1/2$-Lipschitz on $K$ and maps $K$ into
		itself, since
		\[
		\|\Phi(\eta)\|_\infty
		\le\|\Phi(0)\|_\infty+\tfrac12\|\eta\|_\infty
		\le\delta.
		\]
		The Banach contraction principle gives a fixed point
		$\eta^*\in K$, so $G(\eta^*)=0$. Therefore $w_0=z_0$ and
		$w_r=z_r(1+\eta_r^*)$ for $1\le r\le M$ satisfy the desired
		equations, with
		$|w_r|\le(1+\delta)|z_r|<\varepsilon$ for $0\le r\le M$.
	\end{proof}
	
	\section{Proof of the main result}
	\label{sec:proofs}
	
	\begin{proof}[Proof of Theorem~\ref{thm:main-unrooted}]
		Clearly, \textup{(i)} implies \textup{(ii)}, since every nonzero
		element of a hypercyclic algebra generates a hypercyclic algebra.
		By \cite[Theorem~4.1]{AC2026},
		$\mathrm{(ii)}\Rightarrow\mathrm{(iii)}
		\Leftrightarrow\mathrm{(iv)}\Leftrightarrow\mathrm{(v)}$.
		It remains to prove that \textup{(v)} implies \textup{(i)}.
		Let $(n_k)$ be as in \textup{(v)}. To apply
		Theorem~\ref{thm:bcp-criterion}, fix $d\ge1$, a finite nonempty
		set $P\subseteq\mathbb N_0^d\setminus\{0\}$ and nonempty open
		sets $U_1,\ldots,U_d,V,W\subseteq\ell^p(A)$ with $0\in W$.
		Choose $f_j\in U_j$ $(1\le j\le d)$ and $g\in V$, all supported
		on a common nonempty finite set $F$.
		
		In Lemma~\ref{lem:linear-form}, we may choose $s$ with positive
		rational coordinates and all $L_\alpha(s)$ distinct by avoiding
		the finitely many hyperplanes $L_\alpha(s)=L_\gamma(s)$
		$(\alpha,\gamma\in P,\ \alpha\ne\gamma)$.
		After rescaling, we have
		\[
		1=L_\beta(s)<L_\alpha(s)
		\qquad(\alpha\in P\setminus\{\beta\})
		\]
		for some $\beta\in P$. Choose a positive integer $m$ such that
		$ms_j\in\mathbb N$ for every $j$. Then the $mL_\alpha(s)$
		are distinct positive integers.
		
		\smallskip
		\noindent\textbf{Step 1. Cancellation within generations.}
		Put $M=|P|$ and choose $0<\varepsilon<1$ such that
		$B_p(f_j,(|F|(M+1))^{1/p}\varepsilon)\subseteq U_j$
		for every $j$. For $u\sim v$, define
		\[
		\rho(v,u):=\frac{\lambda(b\to u)}{\lambda(b\to v)},
		\]
		where $b$ is any common ancestor of $u$ and $v$.
		This ratio is independent of $b$, since moving farther up
		the tree multiplies both products by the same nonzero factor.
		
		For each $n\in\mathbb Z$ with $F\cap\operatorname{Gen}_n
		\ne\varnothing$, fix $v\in F\cap\operatorname{Gen}_n$.
		We distinguish two cases.
		
		\smallskip
		\noindent\emph{Case 1.}
		$\sup_{u\in\operatorname{Gen}_n}|\rho(v,u)|<\infty$.
		Since
		$\operatorname{Chi}^{n_k}(\operatorname{par}^{n_k}(v))
		\subseteq\operatorname{Gen}_n$,
		the second term in the maximum in
		\eqref{eq:unrooted-cond-2} is bounded by this supremum.
		Hence the first term tends to infinity, giving
		\begin{equation}\label{eq:F1-decay}
			\|B_\lambda^{n_k}e_v\|_p
			=|\lambda(\operatorname{par}^{n_k}(v)\to v)|
			\longrightarrow0.
		\end{equation}
		
		\smallskip
		\noindent\emph{Case 2.}
		$\sup_{u\in\operatorname{Gen}_n}|\rho(v,u)|=\infty$.
		Since $F$ is finite, choose distinct
		$u_i\in\operatorname{Gen}_n\setminus F$ with
		$|\rho(v,u_i)|\to\infty$.
		Applying Lemma~\ref{lem:power-sum} to $(\rho(v,u_i))_{i\ge1}$
		with the exponents $mL_\alpha(s)$ in decreasing order,
		we obtain distinct vertices $b_0,\ldots,b_M$ among the $u_i$
		and scalars $w_0,\ldots,w_M$ with $|w_r|<\varepsilon$ such that
		\begin{equation}\label{eq:exact-cancel}
			\sum_{r=0}^M\rho(v,b_r)w_r^{mL_\alpha(s)}
			=-\sum_{u\in F\cap\operatorname{Gen}_n}
			\rho(v,u)f^\alpha(u)
			\qquad(\alpha\in P).
		\end{equation}
		
		\smallskip
		Now define $f'=(f'_1,\ldots,f'_d)$ by setting
		$f'_j(b_r)=w_r^{ms_j}$ at each vertex selected in Case~2
		and $f'_j(u)=f_j(u)$ elsewhere.
		Since $ms_j\ge1$, each $f'_j$ has at most $|F|(M+1)$
		new coordinates, all of modulus less than $\varepsilon$.
		Thus
		\[
		\|f'_j-f_j\|_p<(|F|(M+1))^{1/p}\varepsilon,
		\qquad f'_j\in U_j\quad(1\le j\le d).
		\]
		
		Fix $\alpha\in P$. Since $(f')^\alpha$ is finitely supported,
		for all sufficiently large $k$, every vertex $u$ in its support
		belonging to $\operatorname{Gen}_n$ shares its $n_k$-th ancestor
		with $v$. Hence $B_\lambda^{n_k}e_u=\rho(v,u)B_\lambda^{n_k}e_v$
		and
		\[
		\sum_{u\in\operatorname{Gen}_n}
		(f')^\alpha(u)B_\lambda^{n_k}e_u
		=\biggl(\sum_{u\in\operatorname{Gen}_n}
		\rho(v,u)(f')^\alpha(u)\biggr)B_\lambda^{n_k}e_v.
		\]
		In Case~1, this expression tends to zero by
		\eqref{eq:F1-decay}. In Case~2, the coefficient in parentheses
		vanishes by \eqref{eq:exact-cancel}, since
		\[
		(f')^\alpha(b_r)
		=\prod_{j=1}^d(w_r^{ms_j})^{\alpha_j}
		=w_r^{mL_\alpha(s)}.
		\]
		Summing over the finitely many generations meeting $F$, we obtain
		\begin{equation}\label{eq:fprime-vanish}
			B_\lambda^{n_k}\bigl((f')^\alpha\bigr)\longrightarrow0
			\qquad(\alpha\in P).
		\end{equation}
		
		\smallskip
		\noindent\textbf{Step 2. Approximation of the target.}
		Following the proof of \cite[Theorem~4.4]{AC2026},
		for each $a\in\operatorname{supp}g$, choose
		$u_{a,k}\in\operatorname{Chi}^{n_k}(a)$ by
		\eqref{eq:unrooted-cond-1} such that
		\begin{equation}\label{eq:forward-diverge}
			|\lambda(a\to u_{a,k})|\longrightarrow\infty.
		\end{equation}
		For fixed $k$, the vertices $u_{a,k}$ are distinct, since
		their $n_k$-th ancestors are distinct. For sufficiently large
		$k$, they lie outside the supports of all $f'_j$.
		Set $h_k=(h_{k,1},\ldots,h_{k,d})$, where
		\[
		h_{k,j}=f'_j+\sum_{a\in\operatorname{supp}g}
		\biggl(\frac{g(a)}{\lambda(a\to u_{a,k})}\biggr)^{s_j}
		e_{u_{a,k}}
		\qquad(1\le j\le d).
		\]
		For each $a,k$, all fractional powers of the quotient are
		taken using the same $m$-th root.
		By \eqref{eq:forward-diverge} and the finiteness of
		$\operatorname{supp}g$, we have $h_{k,j}\to f'_j$.
		
		By disjointness of the supports and the identity
		$B_\lambda^{n_k}e_{u_{a,k}}=\lambda(a\to u_{a,k})e_a$,
		for every $\alpha\in P$ and all sufficiently large $k$,
		\[
		\begin{aligned}
			B_\lambda^{n_k}(h_k^\alpha)
			&=B_\lambda^{n_k}\bigl((f')^\alpha\bigr)
			+\sum_{a\in\operatorname{supp}g}
			\biggl(\frac{g(a)}{\lambda(a\to u_{a,k})}\biggr)^{L_\alpha(s)}
			B_\lambda^{n_k}e_{u_{a,k}}\\
			&=B_\lambda^{n_k}\bigl((f')^\alpha\bigr)
			+\sum_{a\in\operatorname{supp}g}
			g(a)\biggl(\frac{g(a)}{\lambda(a\to u_{a,k})}
			\biggr)^{L_\alpha(s)-1}e_a.
		\end{aligned}
		\]
		Since $L_\beta(s)=1$ and $L_\alpha(s)>1$ for
		$\alpha\in P\setminus\{\beta\}$, it follows from
		\eqref{eq:fprime-vanish} and \eqref{eq:forward-diverge} that
		\[
		B_\lambda^{n_k}(h_k^\beta)\longrightarrow g,
		\qquad
		B_\lambda^{n_k}(h_k^\alpha)\longrightarrow0
		\quad(\alpha\in P\setminus\{\beta\}).
		\]
		As $h_{k,j}\to f'_j\in U_j$, the assumptions of
		Theorem~\ref{thm:bcp-criterion} hold with $N=n_k$ for
		all sufficiently large $k$. This proves \textup{(i)}.
	\end{proof}
	
	\backmatter
	
\section*{Declarations}

\bmhead{Declaration of competing interest}
The authors declare that they have no known competing financial
interests or personal relationships that could have appeared to
influence the work reported in this paper.

\bmhead{Funding}
This work was supported by the National Natural Science Foundation
of China (Grant No.~12571088).

\bmhead{Data availability}
No data were generated or analyzed in this study.

\end{document}